\documentclass[12pt]{article}
\usepackage{graphicx}
\usepackage{color}
\usepackage{amsmath, amsthm, amssymb}
\usepackage[toc,page]{appendix}
\usepackage{subfigure}

\usepackage{mathptmx}
\usepackage{pgfplots}
\usepackage{bm}
\usepackage{graphicx}
\usepackage{subfig}
\usepackage{caption}

\newtheorem{theorem}{Theorem}
\newtheorem{remark}{Remark}

\newtheorem{lemma}{Lemma}
\newtheorem{example}{Example}

\newtheorem{assumption}{Assumption}

\numberwithin{equation}{section}
\allowdisplaybreaks
\begin{document}

\title{\huge\bf Waveform relaxation for parabolic integro-differential equations of Volterra type}
\author{Hermann Brunner \footnotemark[1]
	\and Ronald D. Haynes \footnotemark[2]
	\and Hui Liang \footnotemark[3]}	
 \renewcommand{\thefootnote}{\fnsymbol{footnote}}
 \footnotetext[1]{ Department of Mathematics, Memorial University of Newfoundland, A1C 5S7 St. John's, Newfoundland, Canada;
 	hbrunner@mun.ca. }
\footnotetext[2]{Department of Mathematics, Memorial University of Newfoundland, A1C 5S7 St. John's, Newfoundland, Canada; rhaynes@mun.ca.}
\footnotetext[3]{School of Science, Harbin Institute of Technology, Shenzhen 518055, China; wise2peak@126.com; lianghui@hit.edu.cn \  The research of this author is supported by the National Natural Science Foundation of China (12571424) and Shenzhen Science and
		Technology Program (RCJC20210609103755110, JCYJ20240813104914020).}

\date{}

\maketitle

\begin{abstract}
Parabolic Volterra integro-differential equations (PVIDEs) have rich applications in modelling of phenomena where memory effects play a key role, and they can be viewed as parabolic equations with memory term. Motivated by the waveform relaxation algorithm for the heat equation by Gander and Stuart [SIAM J. Sci. Comput., 19 (1998)], we apply overlapping domain decomposition to PVIDEs and study the effect of the memory kernel on convergence. Unlike classical parabolic equations, PVIDEs with a nonnegative kernel may develop interior extrema, so the classical maximum principle fails. We first present a counterexample to illustrate this breakdown, and then establish a weak continuous maximum principle. Based on this principle, the time-independent barrier functions are constructed that provide uniform upper bounds for the solution under a memory threshold, which is used to obtain the explicit contraction factor for the continuous two-subdomain Schwarz iteration. The PVIDE is discretized in space using a centered second-order finite difference scheme, which gives a linear system of Volterra integro-differential equations (VIDEs). A corresponding discrete weak maximum principle is established for the system of VIDEs, and the decay rate of the Schwarz iteration is proved based on the maximum principle. The analysis is extended to a fully discrete scheme using backward Euler in time and a rectangular quadrature for the memory term, where a discrete barrier function is carefully designed. It is shown that, in the absence of memory, the derived rates reduce exactly to the classical results for the heat equation. Numerical experiments illustrate the theoretical results.
\end{abstract}



\section{Introduction}
Parabolic Volterra integro-differential equations (PVIDEs) are widely used to model physical systems in which memory effects are essential, such as viscoelastic media compression, nuclear reactor dynamics, blow-up phenomena, reaction-diffusion processes, and heat conduction in materials with memory (see for e.g. \cite{Renardy87,BrunnerMustapha11,Zhao16}). In this paper, we consider the following linear PVIDE initial-boundary value problem
\begin{equation}\label{e:model2}
	\left\{\begin{array}{ll}
		\dfrac{\partial u}{\partial t}(x, t) = \mu \dfrac{\partial^2 u}{\partial x^2}(x, t) + \displaystyle\int_0^t K(t, s) u(x, s) \, ds + f(x, t), & 0 < x < L, \; t > 0,  \\
		u(0, t) = g_1(t), & t > 0, \\
		u(L, t) = g_2(t), & t > 0, \\
		u(x, 0) = u_0(x), & 0 \leq x \leq L,
	\end{array}\right.
\end{equation}
where $\mu > 0$ is a constant,
$K, f, g_1, g_2, u_0$ are given functions on their respective domains, and $u$ is the unknown solution.

Waveform relaxation is a class of iterative methods for time-dependent partial differential equations. Its basic idea is to decompose the spatial domain into subdomains, solve the resulting subproblems independently in time, and achieve global convergence through the exchange of interface information. For the heat equation, Gander and Stuart \cite{Martin98} developed a rigorous space-time continuous analysis of waveform relaxation with overlapping domain decomposition, establishing convergence rates based on a maximum principle. Since then, waveform relaxation for heat equations has been studied extensively (see \cite{Haynes23,Martin19,Martin25,Wang26} and the references therein).

It is worth noting that  if $\mu=1$ and $K(t,s)\equiv 0$, the PVIDE \eqref{e:model2} reduces exactly to the heat equation considered in \cite{Martin98}. However, the extension of such convergence theory of waveform relaxation to PVIDEs \eqref{e:model2} is far from straightforward. A key challenge is that the nonnegative memory kernel can produce interior extrema, even when the initial and boundary data are smooth and compatible (see the counterexample in Section \ref{s:21}). Consequently, the classical maximum principle fails for PVIDEs, and the usual approach of constructing barrier functions based on the maximum principle cannot be directly applied.

The present paper aims to fill this gap. We consider a one-dimensional linear PVIDE with a continuous nonnegative kernel and study the overlapping Schwarz waveform relaxation method on two subdomains. First, we demonstrate by a counterexample (see Section \ref{s:21}) that the solution of the PVIDE \eqref{e:model2} does not necessarily obey the classical maximum principle. To overcome this obstacle, we establish a weak continuous maximum principle (see Theorem \ref{thm:max}), which shows that, under nonnegative initial-boundary data and a nonnegative source term, the solution of the PVIDE must remain nonnegative. Based on this principle, we construct time-independent barrier functions that provide uniform bounds on the solution and derive explicit contraction factors for the interface errors for the continuous two-subdomain Schwarz iteration, provided the memory intensity stays below a certain critical threshold. Second, we discretise the spatial variable by a centered finite difference scheme and derive a semi-discrete system of Volterra integro-differential equations (VIDEs). A discrete weak maximum principle for this system is proved and it is used to build analogous discrete barrier functions, leading to explicit contraction factors for the interface and subdomain errors. Third, we extend the analysis to a fully discrete scheme using a backward Euler discretization in time and a right-rectangle quadrature for the memory integral. A specially chosen discrete parameter
ensures the validity of the discrete barrier argument and leads to explicit contraction factors for the fully discrete Schwarz iteration. It is shown that, as the memory vanishes, our contraction factors reduce exactly to the classical rates obtained in \cite{Martin98} for the heat equation.

The remainder of the paper is organized as follows. Section \ref{s:continuous} presents a counterexample illustrating the failure of the classical maximum principle, and establishes the weak continuous maximum principle together with the time-independent barrier function, then analyzes the convergence of the Schwarz iteration at the continuous level for the two-subdomain overlapping decomposition. Section \ref{s:4} introduces the semi-discrete formulation, proves the discrete weak maximum principle, and derives the corresponding convergence estimates. Section \ref{s:full} extends the analysis to the fully discrete level, including the construction of the discrete barrier function and the contraction estimates. Section \ref{s:5} provides the numerical experiments to verify our theoretical results. Finally, Section \ref{s:6} offers concluding remarks and perspectives for future work.

\section{Continuous Schwarz waveform relaxation}\label{s:continuous}
Before introducing the continuous Schwarz waveform relaxation method for the PVIDE \eqref{e:model2}, we first investigate the continuous maximum principle for the solution of the PVIDE \eqref{e:model2}.

\subsection{Continuous maximum principle}\label{s:2}
In this subsection, we first present a counterexample to illustrate that the classical maximum principle fails for the PVIDE \eqref{e:model2}, then alternatively provide a weakly continuous maximum principle.

\subsubsection{A counterexample to the classical maximum principle for PVIDEs}\label{s:21}
Consider the following special case of the PVIDE \eqref{e:model2}
\begin{equation}\label{eq:PVIDE_counter}
	\begin{cases}
		\dfrac{\partial u}{\partial t}(x,t) = \dfrac{\partial^2 u}{\partial x^2}(x,t) + \displaystyle\int_0^t u(x,s)\,ds, & 0<x<1,\ t>0,\\[1.2ex]
		u(0,t)=u(1,t)=0, & t>0,\\
		u(x,0)=\sin(\pi x), & 0\le x\le 1.
	\end{cases}
\end{equation}
We seek a solution of the form
\[
u(x,t) = v(t) \sin(\pi x),
\]
which automatically satisfies the boundary conditions. Substituting it into \eqref{eq:PVIDE_counter} yields
\[
v'(t)\sin(\pi x) = -\pi^2 v(t)\sin(\pi x) + \int_0^t v(s)\,ds \cdot \sin(\pi x).
\]
Thus \(v(t)\) satisfies the following scalar VIDE:
\begin{equation}\label{eq:v_eq}
	v'(t) = -\pi^2 v(t) + \int_0^t v(s)\,ds, \qquad v(0)=1.
\end{equation}
Differentiating \eqref{eq:v_eq} with respect to \(t\), we obtain a second-order ordinary differential equation (ODE):
\[
v''(t) + \pi^2 v'(t) - v(t) = 0.
\]
Its characteristic equation is
\[
r^2 + \pi^2 r - 1 = 0,
\]
with roots
\[
r_1 = \frac{-\pi^2 + \sqrt{\pi^4+4}}{2} > 0, \qquad r_2 = \frac{-\pi^2 - \sqrt{\pi^4+4}}{2} < 0.
\]
Therefore,
\[
v(t) = C_1 e^{r_1 t} + C_2 e^{r_2 t}.
\]
Using \(v(0)=1\) and \(v'(0)=-\pi^2\) (from \eqref{eq:v_eq} at \(t=0\)), we find
\[
C_1 + C_2 = 1, \qquad r_1 C_1 + r_2 C_2 = -\pi^2.
\]
Solving gives
\[
C_1 = \frac{-\pi^2 - r_2}{r_1 - r_2} > 0, \qquad C_2 = \frac{\pi^2 + r_1}{r_1 - r_2}.
\]
Since \(r_1 > 0\), the term \(C_1 e^{r_1 t}\) grows unboundedly as \(t\to\infty\). For any fixed \(T>0\), \(v(t)\) attains its maximum on \([0,T]\) at \(t=T\) due to \(C_1>0\). Thus the maximum of \(u(x,t)\) on the rectangle \([0,1]\times[0,T]\) is achieved at \((x,t) = (1/2, T)\), an interior point in the time direction.

The classical parabolic maximum principle states that for the heat equation (without memory), the maximum of \(u\) is attained either on the initial line \(t=0\) or on the lateral boundaries \(x=0\) or \(x=L\). However, the above example shows that for the PVIDE with memory term, the maximum can be attained in the interior of the domain.

\subsubsection{Weakly continuous maximum principle}\label{s:22}
From the above counterexample, we know that the classical maximum principle is no longer available for the PVIDE, so in this subsection, we will investigate the weakly continuous maximum principle for the PVIDE \eqref{e:model2}.

\begin{assumption}\label{a:1}
	The kernel $K\in C(D)$ with $D := \{(t,s): 0\leq s\leq t\leq T\}$, the source term $f\in C([0,L]\times[0,T])$, the initial data $u_0\in C([0,L])$, and the boundary data $g_1,g_2\in C([0,T])$ satisfy the compatibility conditions $u_0(0)=g_1(0)$, $u_0(L)=g_2(0)$.
\end{assumption}

We first present the existence and uniqueness of the solution for the PVIDE \eqref{e:model2}.
\begin{theorem}\label{thm:eu}
	Under Assumption \ref{a:1}, the PVIDE \eqref{e:model2} admits a unique bounded continuous solution	$u\in C([0,L]\times[0,T])$.
\end{theorem}
\begin{proof}
	Let $G(x,y,t)$ be the Green's function (heat kernel) of the operator $\frac{\partial }{\partial t} - \mu \frac{\partial^2 }{\partial x^2}$ on $(0,L)$ with homogeneous Dirichlet boundary conditions. It is well known that $G(x,y,t)\ge 0$ for all $x, y \in(0,L)$ and $t > 0$, and satisfies
	\begin{equation}\label{e:GD}
		\frac{\partial G}{\partial y}(x,0,t) \ge 0,\quad -\frac{\partial G}{\partial y}(x,L,t) \ge 0 \quad \hbox{for all} \ x\in(0,L),\ t>0,
	\end{equation}
	and it has the following explicit series expansion (see \cite[Section 4.1]{Logan2015})
	\[
	G(x,y,t)=\frac{2}{L}\sum_{n=1}^\infty e^{-\mu (n\pi/L)^2 t}\sin\left(\frac{n\pi x}{L}\right)\sin\left(\frac{n\pi y}{L}\right).
	\]
	
	By Duhamel's principle, the solution $u$ admits the integral representation
	\begin{align}\label{eq:integral}
		u(x,t) = F(x,t) + \int_0^t \int_0^L G(x,y,t-s) \left( \int_0^s K(s,z) u(y,z)\,dz \right) dy\,ds,
	\end{align}
	where
	\begin{align*}
		F(x,t) :=& \int_0^L G(x,y,t) u_0(y)\,dy + \int_0^t \int_0^L G(x,y,t-s) f(y,s)\,dy\,ds  \\
		& + \mu \int_0^t \left[ \frac{\partial G}{\partial y}(x,0,t-s)\, g_1(s) - \frac{\partial G}{\partial y}(x,L,t-s)\, g_2(s) \right] ds
	\end{align*}
	with $F\in C([0,L]\times[0,T])$ due to Assumption 1. By Fubini's theorem, equation \eqref{eq:integral} can be written as a linear Volterra-Fredholm integral equation of the second kind
	\begin{equation}\label{eq:VF}
		u(x,t) = F(x,t) + \int_0^t \int_0^L H(x,y,t,s) u(y,s)\,dy\,ds,
	\end{equation}
	where the kernel $H(x,y,t,s) = \int_s^t G(x,y,t-z) K(z,s) dz$ with $H \in C([0,L]\times[0,L]\times D)$.
	By \cite[Theorem 2.1.13]{Brunner04}, there exists a unique $u \in C([0,L] \times [0,T])$ satisfying \eqref{eq:VF}, which is the weak solution of \eqref{e:model2}. The initial condition follows from $\lim_{t\to0^+}\int_0^L G(x,y,t)u_0(y)\,dy=u_0(x)$. By \eqref{eq:integral} and $G(0,y,t) = G(L,y,t) = 0$, the boundary conditions follows from
	\[
	u(0,t) = \lim_{x\to 0^+}\mu \int_0^t \frac{\partial G}{\partial y}(x,0,t-s)\, g_1(s)ds= g_1(t),
	\]
	and
	\[
	u(L,t) = \lim_{x\to L^-}\mu\int_0^t (-\frac{\partial G}{\partial y}(x,L,t-s))g_2(s)\,ds = g_2(t).
	\]
\end{proof}

Throughout the whole paper, we assume that Assumption \ref{a:1} holds to ensure that the PVIDE \eqref{e:model2} has a unique bounded continuous solution $u\in C([0,L]\times[0,T])$.

Now we state the weakly continuous maximum principle.
\begin{theorem}(Weakly continuous maximum principle)\label{thm:max}
	In addition to Assumption \ref{a:1}, assume that \(K(t,s) \ge 0\) for all \((t,s) \in D\), $f(x,t)\ge 0$ in $(0,L)\times(0,T]$, $u_0(x)\ge 0$ on $[0,L]$, and $g_1(t), g_2(t) \ge 0$ for $t \in (0,T]$. Then the solution $u$ of \eqref{e:model2} satisfies
	\[
	u(x,t)\ge 0 \quad \text{for all } (x, t) \in [0, L] \times [0, T].
	\]
\end{theorem}
\begin{proof}
	By \eqref{e:GD} in the proof of Theorem \ref{thm:eu}, we have $F(x,t)\ge 0$ for $(x,t)\in [0,L]\times[0,T]$ and $H(x,y,t,s) \ge 0$ for $(x,y,t,s)\in [0,L]\times[0,L]\times D$. By the comparison theorem for Volterra integral equations (VIEs) with nonnegative kernels (see \cite[Theorem 2.1.17]{Brunner04}), we know that the solution of \eqref{e:model2} satisfies $u(x,t)\ge 0$ for all $(x,t)\in [0,L]\times[0,T]$.
\end{proof}

Set
\begin{equation}\label{e:Klam}
	\bar K := \max_{0\le s\le t\le T} K(t,s) \quad \hbox{and} \quad
	\lambda := \sqrt{\frac{\bar K\,T}{\mu}}.
\end{equation}
For any function $\phi(\cdot)\in L^{\infty}([0,+\infty))$ we introduce the norm
\[
\|\phi(\cdot)\|_{\infty} := \sup_{t>0} |\phi(t)|.
\]

\begin{theorem}\label{t:boundu}
	Assume $u_0(x)\equiv 0$ and $f(x,t)\equiv 0$ in the PVIDE \eqref{e:model2}. If the kernel satisfies the memory condition
	\begin{equation}\label{e:conditionc}
		\bar K < \frac{\pi^2\mu}{L^2 T}
	\end{equation}
	then there exists a time-independent barrier function
	\[
	\psi(x):=\frac{\sin(\lambda(L-x))}{\sin(\lambda L)}\,\|g_1(\cdot)\|_\infty +\frac{\sin(\lambda x)}{\sin(\lambda L)}\,\|g_2(\cdot)\|_\infty,
	\]
	such that the solution $u$ of \eqref{e:model2} satisfies
	\[
	|u(x,t)|\le \psi(x), \quad \forall (x,t)\in[0,L]\times[0,T].
	\]
\end{theorem}
\begin{proof}
	Define the parabolic operator $\mathcal L v := \frac{\partial v}{\partial t} - \mu \frac{\partial^2 v}{\partial x^2} - \int_0^t K(t,s)v(s)\,ds$. Since $\psi$ is independent of $t$ and $\frac{\partial^2 \psi}{\partial x^2} =-\lambda^2\psi$, we have
	\[
	\mathcal L \psi  = \mu\lambda^2 \psi - \psi \int_0^t K(t,s)\,ds \ge (\mu\lambda^2 - \bar K T)\psi = 0,
	\]
	by noting that $\mu\lambda^2 = \bar K T$ and $\psi(x) \geq 0$ due to $0 \leq \lambda x < \pi$ for $0\leq x\leq L$. In addition,
	\[
	\psi(0)=\|g_1(\cdot)\|_\infty \ge |g_1(t)|,\quad \psi(L)=\|g_2(\cdot)\|_\infty \ge |g_2(t)|,\quad \psi(x)\ge 0=u_0(x).
	\]
	Applying Theorem \ref{thm:max} to $\psi-u$ and $\psi+u$, respectively, we obtain $|u(x,t)|\le \psi(x)$.
\end{proof}

\begin{remark}
	If $K\equiv 0$ (no memory), then $\bar K=0$, and condition \eqref{e:conditionc} holds trivially. In Theorem \ref{t:boundu}, letting $\lambda\to 0$ and using the limit $\sin(\lambda x)/\sin(\lambda y) \to x/y$ as $\lambda\to 0$, yields
	\[
	|u(x,t)|\le \frac{L-x}{L}\|g_1(\cdot)\|_\infty + \frac{x}{L}\|g_2(\cdot)\|_\infty,
	\]
	which is the classical bound for the heat equation (see \cite[Corollary 2.2]{Martin98}).
\end{remark}

\subsection{Two domain overlapping Schwarz waveform relaxation}\label{s:3}
\begin{figure}[htbp]
	\hspace*{0.5cm}\begin{tikzpicture}[scale = 1,line width = 1pt]
		\path (0, 0) coordinate (p00);
		\path (0, 4) coordinate (p01);
		\path (10, 4) coordinate (p11);
		\path (10, 0) coordinate (p10);
		\path (4, 0) coordinate (p40);
		\path (6, 0) coordinate (p60);
		\path (4, 4) coordinate (p44);
		\path (6, 4) coordinate (p64);
		\draw[color = black,line width = 1pt] (p00)--(p01)--(p11)--(p10)--cycle;
		\draw[color = black,line width = 1pt, fill = blue!20, very thick, minimum size = 10mm] (p40)--(p60)--(p64)--(p44)--cycle;
		\draw [<->,line width = 1.5pt] (0, 5) node (yaxis) [above] {$t$}
		|- (11, 0) node (xaxis) [right] {$x$};
		\path (-0.25, -0.25) node(axis0){$O$};
		\path (2, 2) node(text1)[ ]{$\Omega_1$};
		\path (8, 2) node(text2)[ ]{$\Omega_2$};
		\path (5, 2) node(text3)[ ]{$\Omega_1\cap\Omega_2$};
		\path (4, -0.4) node(text4)[]{$\alpha L$};
		\path (6, -0.4) node(text5)[]{$\beta L$};
		\path (10, -0.4) node(text6)[]{$L$};
		\path (-0.4, 4) node(text7)[ ]{$T$};
	\end{tikzpicture}
	\caption{Decomposition into two overlapping subdomains}
	\label{fig:twodomains}
\end{figure}
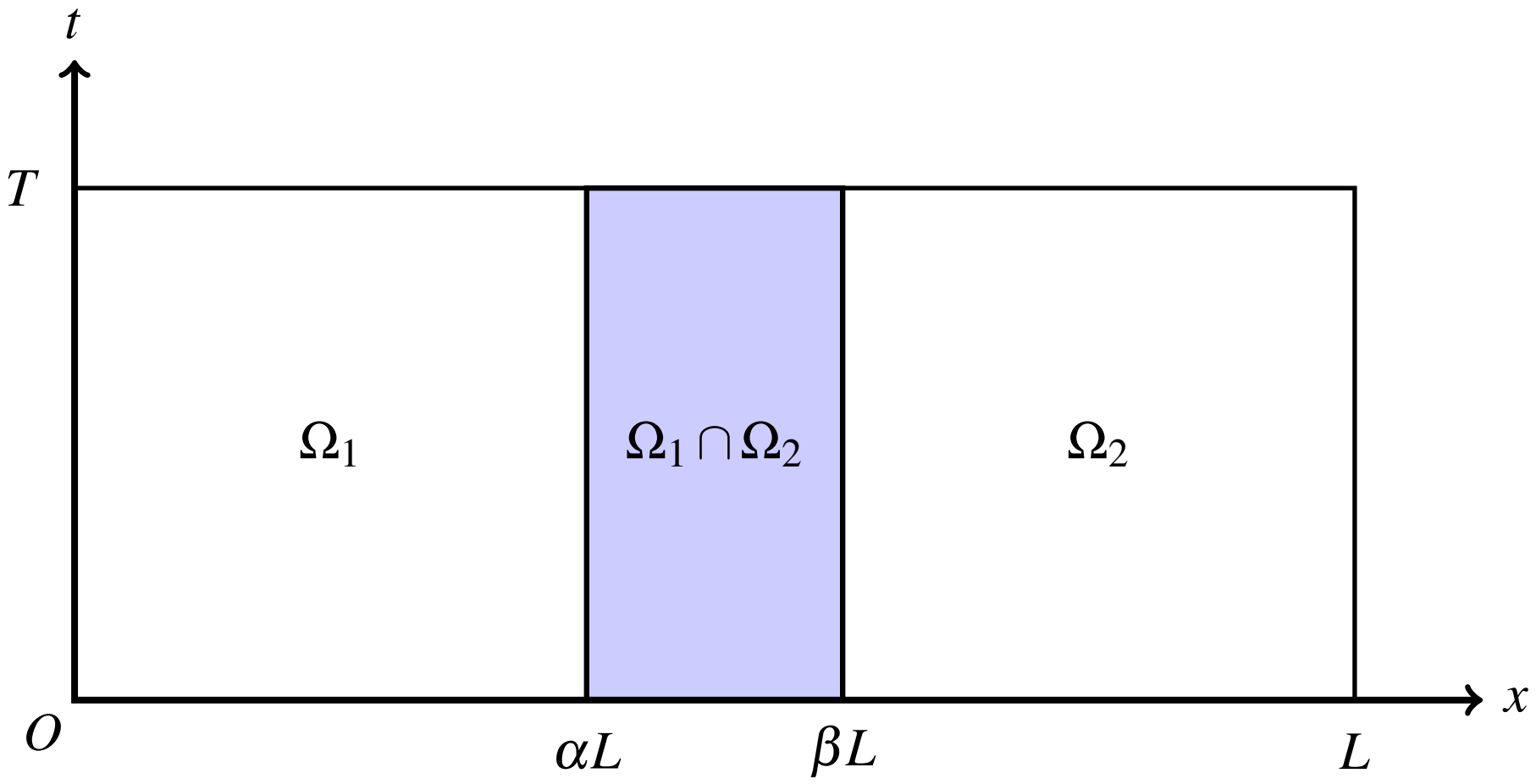

We decompose the domain $\Omega = [0, L] \times [0, + \infty)$ into two overlapping subdomains $\Omega_1 = [0, \beta L] \times [0, + \infty )$ and $\Omega_2 = [\alpha L, L] \times [0, + \infty)$, where $L>0$ and $0 < \alpha < \beta < 1$. The overlap between $\Omega_1$ and $\Omega_2$ is $[\alpha L, \beta L] \times [0, + \infty)$, which is non-empty since $\beta-\alpha >0$ (see Fig. \ref{fig:twodomains}).

The solution $u(x, t)$ of \eqref{e:model2} can be obtained from the solutions $v(x, t)$ on $\Omega_1$ and $w(x, t)$ on $\Omega_2$, which satisfy the equations
\begin{equation}\label{e:2d12}
	\left\{\begin{array}{ll}
		\dfrac{\partial v}{\partial t}(x, t) = \mu \dfrac{\partial^2 v}{\partial x^2}(x, t) + \displaystyle\int_0^t K(t, s) v(x, s) \, ds + f(x, t), & 0 < x < \beta L, \; t > 0,  \\
		v(0, t) = g_1(t), & t > 0, \\
		v(\beta L, t) = w(\beta L, t), & t > 0, \\
		v(x, 0) = u_0(x), & 0 \leq x \leq \beta L,
	\end{array}\right.
\end{equation}
and
\begin{equation}\label{e:2d22}
	\left\{\begin{array}{ll}
		\dfrac{\partial w}{\partial t}(x, t) = \mu \dfrac{\partial^2 w}{\partial x^2}(x, t) + \displaystyle\int_0^t K(t, s) w(x, s) \, ds + f(x, t), & \alpha L < x < L, \; t > 0,  \\
		w(\alpha L, t) = v(\alpha L, t), & t > 0, \\
		w(L, t) = g_2(t), & t > 0, \\
		w(x, 0) = u_0(x), & \alpha L \leq x \leq L.
	\end{array}\right.
\end{equation}
Note that $v = u$ on $\Omega_1$ and $w = u$ on $\Omega_2$ are solutions to \eqref{e:2d12} and \eqref{e:2d22}. The Schwarz waveform relaxation algorithm proceeds as follows: for $k=0,1, \ldots$
{\small\begin{equation}\label{e:3d12}
		\left\{\begin{array}{ll}
			\dfrac{\partial v^{k+1}}{\partial t}(x, t) = \mu \dfrac{\partial^2 v^{k+1}}{\partial x^2}(x, t) + \displaystyle\int_0^t K(t, s) v^{k+1}(x, s) \, ds + f(x, t), & 0 < x < \beta L,
			t > 0,  \\
			v^{k+1}(0, t) = g_1(t), & t > 0, \\
			v^{k+1}(\beta L, t) = w^{k}(\beta L, t), & t > 0, \\
			v^{k+1}(x, 0) = u_0(x), & 0 \leq x \leq \beta L,
		\end{array}\right.
\end{equation}}
and
{\small\begin{equation}\label{e:3d22}
		\left\{\begin{array}{ll}
			\dfrac{\partial w^{k+1}}{\partial t}(x, t) = \mu \dfrac{\partial^2 w^{k+1}}{\partial x^2}(x, t) + \displaystyle\int_0^t K(t, s) w^{k+1}(x, s) \, ds + f(x, t), & \alpha L < x < L,  t > 0,  \\
			w^{k+1}(\alpha L, t) = v^{k}(\alpha L, t), & t > 0, \\
			w^{k+1}(L, t) = g_2(t), & t > 0, \\
			w^{k+1}(x, 0) = u_0(x), & \alpha L \leq x \leq L.
		\end{array}\right.
\end{equation}}
By Theorem \ref{thm:eu}, we know that \eqref{e:3d12} and \eqref{e:3d22} are well-posed for given $w^{0}(\beta L, \cdot)$, $v^{0}(\alpha L, \cdot)$ $\in C[0, T]$ satisfying the compatibility conditions $w^{0}(\beta L, 0) = u_0(\beta L)$ and $v^{0}(\alpha L, 0) = u_0(\alpha L)$. This method decomposes the spatial domain into two overlapping subdomains, solves the PVIDE on each subdomain in parallel, and exchanges interface values after each iteration.

Let $d^k:= v-v^k$ and $e^k:= w-w^k$. Then by \eqref{e:model2}, \eqref{e:3d12} and \eqref{e:3d22}, we have
\begin{equation}\label{e:er12}
	\left\{\begin{array}{ll}
		\dfrac{\partial d^{k+1}}{\partial t}(x, t) = \mu \dfrac{\partial^2 d^{k+1}}{\partial x^2}(x, t) + \displaystyle\int_0^t K(t, s) d^{k+1}(x, s) \, ds, & 0 < x < \beta L,
		t > 0,  \\
		d^{k+1}(0, t) = 0, & t > 0, \\
		d^{k+1}(\beta L, t) = e^{k}(\beta L, t), & t > 0, \\
		d^{k+1}(x, 0) = 0, & 0 \leq x \leq \beta L,
	\end{array}\right.
\end{equation}
and
\begin{equation}\label{e:er22}
	\left\{\begin{array}{ll}
		\dfrac{\partial e^{k+1}}{\partial t}(x, t) = \mu \dfrac{\partial^2 e^{k+1}}{\partial x^2}(x, t) + \displaystyle\int_0^t K(t, s) e^{k+1}(x, s) \, ds, & \alpha L < x < L,  t > 0,  \\
		e^{k+1}(\alpha L, t) = d^{k}(\alpha L, t), & t > 0, \\
		e^{k+1}(L, t) = 0, & t > 0, \\
		e^{k+1}(x, 0) = 0, & \alpha L \leq x \leq L.
	\end{array}\right.
\end{equation}

Denote
\[
\rho(\lambda) := \frac{\sin(\lambda \alpha L)}{\sin(\lambda \beta L)}\cdot\frac{\sin(\lambda (1-\beta)L)}{\sin(\lambda (1-\alpha)L)},
\]
recalling that $\lambda=\sqrt{\frac{\bar K\,T}{\mu}}$ was defined in \eqref{e:Klam}. In order to ensure that $0 <\rho(\lambda) < 1$, instead of the memory condition \eqref{e:conditionc}, in the following, we assume that the kernel satisfies the following stronger memory condition:
\begin{equation}\label{e:conditionc2}
	\bar K < \frac{\pi^2\mu}{4L^2 T}.
\end{equation}
In fact, now $0 < \lambda < \frac{\pi}{2L}$, and $0<\lambda \alpha L < \lambda \beta L < \lambda L < \pi/2$. Since $0 < \sin(\lambda \alpha L) < \sin(\lambda \beta L)$ due to that $\sin(x)$ is an increasing function for $x \in (0, \pi/2)$, and similarly $0 <\sin(\lambda (1-\beta)L) < \sin(\lambda (1-\alpha)L)$, then $0 <\rho(\lambda) < 1$.

We have the following error decay result.
\begin{lemma}\label{l:convergenceit}
	Assume that the memory condition \eqref{e:conditionc2} holds. Then the Schwarz iteration \eqref{e:3d12}-\eqref{e:3d22} converges, and the errors at the interface points decay with the following two-step contraction rate:
	\[
	\| d^{k+2}(\alpha L, \cdot) \|_{\infty} \le \rho(\lambda)   \, \| d^k(\alpha L, \cdot) \|_{\infty},
	\]
	and
	\[
	\| e^{k+2}(\beta L, \cdot) \|_{\infty} \le \rho(\lambda)   \, \| e^k(\beta L, \cdot) \|_{\infty}.
	\]
\end{lemma}
\begin{proof}
	By Theorem \ref{t:boundu}, we obtain that at the interface $x=\alpha L$ and $x=\beta L$,
	\begin{equation}\label{e:ekv}
		\| d^{k+1}(\alpha L,\cdot) \|_{\infty} \le \frac{\sin(\lambda \alpha L)}{\sin(\lambda \beta L)} \, \| e^k(\beta L,\cdot) \|_{\infty},
	\end{equation}
	and
	\begin{equation}\label{e:ekw}
		\| e^{k+1}(\beta L,\cdot) \|_{\infty} \le \frac{\sin(\lambda (1-\beta)L)}{\sin(\lambda (1-\alpha)L)} \, \| d^k(\alpha L,\cdot) \|_{\infty}.
	\end{equation}
	
	Combining \eqref{e:ekv} and \eqref{e:ekw} yields the two-step estimates
	\[
	\| d^{k+2}(\alpha L,\cdot) \|_{\infty} \le \rho(\lambda) \, \| d^k(\alpha L,\cdot) \|_{\infty},
	\]
	and similarly we can obtain the estimate for $e^{k+2}(\beta L,\cdot)$.
\end{proof}

For any function $g(\cdot, t)$ in $L^{\infty}([a,b], L^{\infty})$ we introduce the norm
\[
\|g(\cdot, \cdot)\|_{\infty, \infty} := \sup_{a \leq x \leq b} \|g(x, \cdot)\|_{\infty}.
\]

\begin{theorem}\label{t:conticonver}
	Assume that the memory condition \eqref{e:conditionc2} holds. Then  for the PVIDE \eqref{e:model2}, the Schwarz iteration \eqref{e:3d12}-\eqref{e:3d22} converges, and the error decay as
	\begin{align*}
		\| d^{2k+1}(\cdot, \cdot) \|_{\infty, \infty}= \sup_{0 \leq x \leq \beta L} \|d^{2k+1}(x, \cdot)\|_{\infty}  &\le \rho^k(\lambda) \, \| e^0(\beta L, \cdot) \|_\infty,  \\
		\| e^{2k+1}(\cdot, \cdot) \|_{\infty, \infty} = \sup_{\alpha L \leq x \leq L} \|e^{2k+1}(x, \cdot)\|_{\infty} &\le \rho^k(\lambda) \, \| d^0(\alpha L, \cdot) \|_\infty.
	\end{align*}
\end{theorem}
\begin{proof}
	By Theorem \ref{t:boundu},
	\[
	|d^{2k+1}(x,t)| \le \frac{\sin(\lambda x)}{\sin(\lambda \beta L)}\, \|e^{2k}(\beta L,\cdot)\|_\infty, \quad 0 \le x \le \beta L.
	\]
	Since \(0<\lambda x<\lambda \beta L<\pi/2\), the sine function is positive and increasing, hence $\frac{\sin(\lambda x)}{\sin(\lambda \beta L)} \le 1$, which together with Lemma \ref{l:convergenceit}, yields
	\[
	\|d^{2k+1}\|_{\infty,\infty} \le \|e^{2k}(\beta L,\cdot)\|_\infty \leq  \rho^k(\lambda)\,\|e^0(\beta L,\cdot)\|_\infty,
	\]
	and the estimate for $e^{2k+1}$ can be obtained similarly.
\end{proof}

\begin{remark}
	If $K\equiv 0$, then $\bar K=0$ and $\lambda=0$. The convergence rate in Theorem \ref{t:conticonver} becomes
	\[
	\rho(0) = \frac{\alpha L}{\beta L} \cdot \frac{(1-\beta)L}{(1-\alpha)L} = \frac{\alpha(1-\beta)}{\beta(1-\alpha)},
	\]
	which is exactly the classical continuous Schwarz waveform relaxation rate for the heat equation obtained by Gander and Stuart \cite[Theorem 2.4]{Martin98}.
\end{remark}

\section{Semi-discrete case}\label{s:4}
\subsection{Spatial semi-discretization and maximum principle}
Let $N\geq 1$ be a given positive integer and $h := \frac{L}{N + 1}$ be the uniform spatial stepsize. Then the spatial grid with \(N+1\) points are defined as $x_i = i h$ for $i=0,1,\dots, N+1$. Consider the PVIDE \eqref{e:model2} continuous in time, but discretized in space using a centered second-order finite difference scheme on a grid with $N$ grid points for the second derivative, that is
\[
\frac{\partial^2 u}{\partial x^2}(x_i,t) \approx \frac{u_{i-1}(t) - 2u_i(t) + u_{i+1}(t)}{h^2},\qquad i=1, \dots, N.
\]
Denote \(u_i(t) \approx u(x_i,t)\). The semi-discrete equation becomes
\begin{equation}\label{e:semid}
	\frac{d u_i}{dt}(t) = \mu \frac{u_{i-1}(t)-2u_i(t)+u_{i+1}(t)}{h^2} + \int_0^t K(t,s) u_i(s) ds + f_i(t),
\end{equation}
where \(f_i(t)=f(x_i,t)\). The boundary conditions give \(u_0(t) = g_1(t)\) and \(u_{N+1}(t) = g_2(t)\).

Let \(\bm{u}(t) := (u_1(t), u_2(t), \dots, u_{N}(t))^T \in \mathbb{R}^{N}\). Then the system can be written as the linear system of VIDEs
\begin{equation}\label{e:VIDE2}
	\left\{\begin{array}{ll}
		\dfrac{d\bm{u}}{d t}(t)  = \mu \bm{A}_N \bm{u}(t) + \displaystyle\int_0^t K(t, s) \bm{u}(s) \, ds + \bm{f}(t), \;  t > 0,  \\
		\bm{u}(0)  = \bm{u}_0,
	\end{array}\right.
\end{equation}
where the $N \times N$ matrix $\bm{A}_N$, the vector valued function $\bm{f}(t)$ and the initial condition $\bm{u}_0$ are given by
\[
\bm{A}_N = \frac{1}{h^2}
\begin{pmatrix}
	-2 & 1 & & & \\
	1 & -2 & 1 & & \\
	& \ddots & \ddots & \ddots & \\
	& & 1 & -2 & 1 \\
	& & & 1 & -2
\end{pmatrix},
\]
\[
\bm{f}(t) :=  \left(\begin{array}{c}
	f(x_1, t) + \frac{\mu }{h^2}g_1(t)\\
	f(x_2, t) \\
	\vdots\\
	f(x_{N-1}, t)\\
	f(x_{N}, t) + \frac{\mu }{h^2}g_2(t) \\
\end{array}\right),\
\bm{u}_0 := \left(\begin{array}{c}
	u_0(x_1) \\
	u_0(x_2) \\
	\vdots \\
	u_0(x_N) \\
\end{array}\right).
\]

\begin{remark}\label{rem:2.1}
	It is well-known that the matrix \(\bm{A}_N\) is symmetric negative definite, with eigenvalues
	\[
	\lambda_j = -\frac{4}{h^2}\sin^2\left(\frac{j\pi}{2(N+1)}\right),\quad j=1, \dots, N,
	\]
	and the corresponding eigenvectors are $\boldsymbol{v}^{(j)} = (\sin(j\pi x_i/L))_{i=1}^N$. Consequently, the matrix exponential \(\exp(\mu t \bm{A}_N)\) has all entries nonnegative for any \(t\ge 0\) (see \cite[Theorem 2.5]{Martin98}). This property is crucial for the following semi-discrete maximum principle.
\end{remark}

We denote the $i$-th component of a vector valued function $\bm{v}(t)$ by $\bm{v}(i, t)$ and $\bm{v}(t) \geq \bm{u}(t)$ is understood component-wise. We now state and prove a discrete maximum principle for the semi-discrete system \eqref{e:VIDE2}. This principle generalizes the classical maximum principle for parabolic equations to the integro-differential case.

\begin{theorem}(Semi-discrete maximum principle)\label{t:semimax}
	Assume that $\bm{u}(t)$ solves the semi-discrete equation \eqref{e:VIDE2} with $\bm{f}(t) = (f_1(t), 0, \dots, 0, f_2(t))^T$ and $\bm{u}(0) = (u_1(0),$ $ \dots,u_N(0))^T$. If $f_1(t)$ and $f_2(t)$ are non-negative for $t \geq 0$ and $\bm{u}(0) \geq 0$, then
	\[
	\bm{u}(t) \geq 0 \quad \hbox{for} \quad 0 \leq t \leq T.
	\]
\end{theorem}
\begin{proof}
	Similar to \cite{Martin98}, by Duhamel's principle the solution $\bm{u}$ is given by
	\begin{align*}
		\bm{u}(t)  = & \exp \left( \mu t \bm{A}_N \right) \bm{u}(0) + \int_0^t \exp \left( \mu (t - s) \bm{A}_N\right) \left[ \int_0^s K(s, z) \bm{u}(z) \, dz + \bm{f}(s) \right] \, ds\\
		= & \exp \left( \mu t \bm{A}_N \right) \bm{u}(0) + \int_0^t \left[ \left( \int_s^t \exp \left( \mu (t - z) \bm{A}_N \right) K(z, s) \, dz \right) \bm{u}(s) \right] \, ds \\
		& + \int_0^t \exp \left( \mu (t - s)\bm{A}_N \right) \bm{f}(s) \, ds.
	\end{align*}
	where we used Fubini's theorem to interchange the order of integration. By \cite[Theorem 2.5]{Martin98}, we know that the matrix $\exp \left( \mu t \bm{A}_N \right)$ contains only non-negative entries, so does the integral $\int_s^t \exp \left( \mu (t - z) \bm{A}_N \right) K(z, s) \, dz$ due to $K(t, s) \geq 0$. Thus, the above equation is a linear VIE of the second kind with a nonnegative kernel. The desired result is obtained by the comparison theorem for VIEs (see \cite[Theorem 2.1.17]{Brunner04}).
\end{proof}

\begin{theorem}\label{t:dmax}
	Assume that the memory condition \eqref{e:conditionc2} holds. Then the solution of the VIDE \eqref{e:VIDE2} with \(\bm{u}(0)=0\) and $\bm{f}(t) = \left( \frac{\mu}{h^2}g_1(t), 0, \dots, 0, \frac{\mu}{h^2}g_2(t) \right)^T$ satisfies
	\begin{equation}\label{e:ui}
		\|\bm{u}(i,\cdot)\|_\infty \le \psi_i,\ \quad i=1,\dots, N,
	\end{equation}
	where
	\[
	\psi_i := \frac{\sin(\lambda(L-x_i))}{\sin(\lambda L)}\,\|g_1(\cdot)\|_\infty + \frac{\sin(\lambda x_i)}{\sin(\lambda L)}\,\|g_2(\cdot)\|_\infty,\ \quad i=0, 1,\dots, N+1,
	\]
	and $\lambda=\sqrt{\frac{\bar K\,T}{\mu}}$ was defined in \eqref{e:Klam}.
\end{theorem}
\begin{proof}
	It is obvious that \(\psi_0 = \|g_1(\cdot)\|_\infty\), \(\psi_{N+1} = \|g_2(\cdot)\|_\infty\), and $\psi_i$ are strictly positive for $i=1, \dots, N$. Let \(\bm{\psi} := (\psi_1, \dots, \psi_N)^T \in\mathbb{R}^N\). Then the $i$-th component of $\bm{A}_N\bm{\psi}$ satisfies
	\[
	(\bm{A}_N\bm{\psi})_i = \frac{\psi_{i-1}-2\psi_i+\psi_{i+1}}{h^2}, \quad i = 1, \dots, N.
	\]
	Since both \(\sin(\lambda x)\) and \(\sin(\lambda(L-x))\) satisfy the recurrence
	\[
	\sin(\lambda(x_{i-1}))+\sin(\lambda(x_{i+1})) = 2\cos(\lambda\Delta x)\sin(\lambda x_i),
	\]
	the same holds for their linear combination \(\bm{\psi}\). Hence
	\[
	(\bm{A}_N\bm{\psi})_i = -\kappa\,\psi_i,
	\]
	where $\kappa := \frac{2(1-\cos(\lambda h))}{h^2} \le \lambda^2$ by using the elementary inequality \(\frac{2(1-\cos z)}{z^2} \le 1\) for all \(z\in\mathbb{R}\). Therefore,
	\[
	\mu (\bm{A}_N\bm{\psi})_i + \bar K T\,\psi_i = (-\mu\kappa + \bar K T)\psi_i \ge (-\mu\lambda^2 + \bar K T)\psi_i = 0
	\]
	due to \(\mu\lambda^2 = \bar K T\). Thus
	\begin{equation}\label{e:zhongjian}
		\mu \bm{A}_N\bm{\psi} + \bar K T\,\bm{\psi} \ge 0 \quad \text{componentwise}.
	\end{equation}
	
	Since \(\bm{u}(0)=0\), the solution of \eqref{e:VIDE2} can be written as
	\[
	\bm{u}(t) = \int_0^t e^{\mu (t-s)\bm{A}_N} \left[ \int_0^s K(s,z)\bm{u}(z)\,dz + \bm{f}(s) \right] ds.
	\]
	Define \(\bm{w}(t) := \bm{\psi} - \bm{u}(t)\). Then \(\bm{w}(0) = \bm{\psi}\ge 0\), and the boundary terms are nonnegative, that is
	\[
	w_0(t) = \psi_0 - g_1(t) = \|g_1(\cdot)\|_\infty - g_1(t) \ge 0,\quad w_{N+1}(t) = \|g_2(\cdot)\|_\infty - g_2(t) \ge 0.
	\]
	Moreover,
	\begin{align*}
		\frac{d\bm{w}}{dt} - \mu \bm{A}_N\bm{w} - \int_0^t K(t,s)\bm{w}(s)\,ds = & -\mu \bm{A}_N\bm{\psi} - \int_0^t K(t,s)\bm{\psi}\,ds + \bm{f}(t) =: \bm{F}(t).
	\end{align*}
	In addition, by \eqref{e:zhongjian},
	\[
	\bm{F}(t)\geq  -\mu \bm{A}_N\bm{\psi} - \bar K T\,\bm{\psi} + \bm{f}(t) \geq \bm{f}(t),
	\]
	due to \(\bm{\psi}\ge 0\) and \(K\ge 0\). But \(\bm{f}(t)\) has nonnegative components because \(g_1,g_2\ge 0\). Hence $\bm{F}(t) \geq 0$. Thus by Theorem \ref{t:semimax}, we conclude \(\bm{w}(t)\ge 0\) for all \(t\), i.e., \(\bm{u}(t)\le \bm{\psi}\), and similarly we can get \(-\bm{u}(t)\le \bm{\psi}\). Therefore \(|\bm{u}(t)|\le \bm{\psi}\), and \eqref{e:ui} follows.
\end{proof}

\subsection{Domain decomposition and waveform relaxation}
We decompose the domain into two overlapping subdomains $\Omega_1$ and $\Omega_2$, and assume for simplicity that $\alpha L$ falls on the grid point $i = a$ and $\beta L$ on the grid point $i = b$. Then $a h = \alpha L$ and $b h = \beta L$. For notational convenience we define
\begin{align*}
	\bm{f}^1(\bm{x}, y, z) := & \left( \bm{x}(1) + \frac{\mu }{h^2}y, \, \bm{x}(2), \dots, \bm{x}(b - 2), \, \bm{x}(b - 1) + \frac{\mu }{h^2} z\right)^T,\\
	\bm{f}^2(\bm{x}, y, z) := & \left(\bm{x}(a + 1) + \frac{\mu }{h^2}y,\, \bm{x}(a + 2), \dots, \bm{x}(N - 1),\, \bm{x}(N) + \frac{\mu }{h^2}z \right)^T.
\end{align*}
As in the continuous case, the solution $\bm{u}(t)$ of the VIDE \eqref{e:VIDE2} can be obtained from the solutions $\bm{v}(t)$ on $\Omega_1$ and $\bm{w}(t)$ on $\Omega_2$, which satisfy the equations
\[
\left\{\begin{array}{ll}
	\dfrac{\partial\bm{v}}{\partial t}(t)  = \mu \bm{A}_{b-1} \bm{v}(t) + \displaystyle\int_0^t K(t, s) \bm{v}(s) \, ds + \bm{f}^1(\bm{f}(t), g_1(t), \bm{w}(b - a, t)), \; t > 0,  \\
	\bm{v}(j, 0)  = \bm{u}_0(j), \quad 1 \leq j < b,
\end{array}\right.
\]
and
\[
\left\{\begin{array}{ll}
	\dfrac{\partial\bm{w}}{\partial t}(t)  = \mu \bm{A}_{N-a}\bm{w}(t) + \displaystyle\int_0^t K(t, s)\bm{w}(s) \, ds + \bm{f}^2(\bm{f}(t), \bm{v}(a, t), g_2(t)), \; t > 0,  \\
	\bm{w}(j-a, 0)  = \bm{u}_0(j),\quad a < j \leq N.
\end{array}\right.
\]

Applying the Schwarz iteration to the above two equations, we obtain
{\small\begin{equation}\label{e:vk}
		\left\{\begin{array}{ll}
			\dfrac{\partial\bm{v}^{k+1}}{\partial t}(t)  = \mu \bm{A}_{b-1} \bm{v}^{k+1}(t) + \displaystyle\int_0^t K(t, s) \bm{v}^{k+1}(s) \, ds + \bm{f}^1(\bm{f}(t), g_1(t), \bm{w}^{k}(b - a, t)),  t > 0,  \\
			\bm{v}^{k+1}(j, 0)  = \bm{u}_0(j), \quad 1 \leq j < b,
		\end{array}\right.
\end{equation}}
and
{\small\begin{equation}\label{e:wk}
		\left\{\begin{array}{ll}
			\dfrac{\partial\bm{w}^{k+1}}{\partial t}(t) = \mu \bm{A}_{N-a} \bm{w}^{k+1}(t) + \displaystyle\int_0^t K(t, s) \bm{w}^{k+1}(s) \, ds + \bm{f}^2(\bm{f}(t), \bm{v}^{k}(a, t), g_2(t)),  t > 0,  \\
			\bm{w}^{k+1}(j-a, 0) = \bm{u}_0(j), \quad a < j \leq N.
		\end{array}\right.
\end{equation}}
It is worth noting that \eqref{e:vk} and \eqref{e:wk} are initial-value problem of linear VIDEs with unknowns $\bm{v}^{k+1}(t)$ and $\bm{w}^{k+1}(t)$, respectively. By \cite[Theorem 3.1.1]{Brunner04}, we know that both of these two initial value problems have a continuous solution for any given continuous initial functions $\bm{v}^{0}(a, t)$ and 
$\bm{w}^{0}(b - a, t)$.

Let $\bm{d}^k(t) := \bm{v}^k(t) - \bm{v}(t)$ and $\bm{e}^k(t) := \bm{w}^k(t) - \bm{w}(t)$. Then we obtain the error equations
\begin{equation}\label{e:vkwucha}
	\left\{\begin{array}{ll}
		\dfrac{\partial\bm{d}^{k+1}}{\partial t}(t)  = \mu \bm{A}_{b-1} \bm{d}^{k+1}(t) + \displaystyle\int_0^t K(t, s) \bm{d}^{k+1}(s) \, ds + \bm{f}^1(\bm{0}, 0, \bm{e}^{k}(b - a, t)),  t > 0,  \\
		\bm{d}^{k+1}(0)  = 0,
	\end{array}\right.
\end{equation}
and
\begin{equation}\label{e:wkwucha}
	\left\{\begin{array}{ll}
		\dfrac{\partial\bm{e}^{k+1}}{\partial t}(t)  = \mu \bm{A}_{N-a} \bm{e}^{k+1}(t) + \displaystyle\int_0^t K(t, s) \bm{e}^{k+1}(s) \, ds + \bm{f}^2(\bm{0}, \bm{d}^{k}(a, t), 0), \; t > 0,  \\
		\bm{e}^{k+1}(0)  = 0.
	\end{array}\right.
\end{equation}

\begin{lemma}\label{t:semiwucha}
	Assume that the memory condition \eqref{e:conditionc2} holds. Then the Schwarz iteration \eqref{e:vk}--\eqref{e:wk} for the semi-discrete system converges, and the errors at the interface points satisfy the two-step estimates
	\[
	\| \bm{d}^{k+2}(a,\cdot) \|_\infty \le \rho(\lambda)   \, \| \bm{d}^k(a,\cdot) \|_\infty,\quad
	\| \bm{e}^{k+2}(b-a,\cdot) \|_\infty \le \rho(\lambda)   \, \| \bm{e}^k(b-a,\cdot) \|_\infty.
	\]
\end{lemma}
\begin{proof}
	By Theorem \ref{t:dmax}, we know that at the interfaces $x=\alpha L$ and $x=\beta L$,
	\[
	\| \bm{d}^{k+1}(a,\cdot) \|_\infty \le \frac{\sin(\lambda \alpha L)}{\sin(\lambda \beta L)} \, \| \bm{e}^k(b-a,\cdot) \|_\infty,
	\]
	and
	\[
	\| \bm{e}^{k+1}(b-a,\cdot) \|_\infty \le \frac{\sin(\lambda (1-\beta)L)}{\sin(\lambda (1-\alpha)L)} \, \| \bm{d}^k(a,\cdot) \|_\infty.
	\]
	Thus,
	\[
	\| \bm{d}^{k+2}(a,\cdot) \|_\infty \le \frac{\sin(\lambda \alpha L)}{\sin(\lambda \beta L)}\,
	\| \bm{e}^{k+1}(b-a,\cdot) \|_\infty \le \rho(\lambda)   \, \| \bm{d}^k(a,\cdot) \|_\infty.
	\]
	The estimate for $\bm{e}^{k+2}$ follows analogously.
\end{proof}

\begin{theorem}\label{t:semiwucha2}
	Assume that the memory condition \eqref{e:conditionc2} holds. Then
	\begin{align*}
		\| \bm{d}^{2k+1}(\cdot, \cdot) \|_{\infty, \infty} := & \max_{1\leq j < b}\| \bm{d}^{2k+1}(j, \cdot) \|_{\infty} \leq  \rho^k(\lambda) \| \bm{e}^{0}(b-a, \cdot) \|_{\infty}, \\
		\|\bm{e}^{2k+1}(\cdot, \cdot) \|_{\infty, \infty} := &\max_{1\leq j < N-a}\| \bm{e}^{2k+1}(j, \cdot) \|_{\infty} \leq  \rho^k(\lambda) \| \bm{d}^{0}(a, \cdot) \|_{\infty}.
	\end{align*}
\end{theorem}
\begin{proof}
	By Theorem \ref{t:dmax}, we have
	\[
	\|\bm{d}^{k+1}(j,\cdot)\|_\infty \le \frac{\sin(\lambda x_j)}{\sin(\lambda \beta L)}\,\|\bm{e}^{k}(b-a,\cdot)\|_\infty, \quad 1\le j< b.
	\]
	Since \(0<\lambda x_j < \lambda \beta L < \pi/2\) for $1\le j< b$, the sine function is strictly increasing, so
	\[
	\max_{1\le j< b} \frac{\sin(\lambda x_j)}{\sin(\lambda \beta L)} = \frac{\sin(\lambda (b-1)h)}{\sin(\lambda \beta L)} < 1.
	\]
	Hence we have
	\[
	\|\bm{d}^{2k+1}(\cdot,\cdot)\|_{\infty,\infty} \le \|\bm{e}^{2k}(b-a,\cdot)\|_\infty,
	\]
	which together with Lemma \ref{t:semiwucha} yields the first inequality, and the second one can be proved similarly.
\end{proof}

\begin{remark}\label{r:che}
	By Theorem \ref{t:semiwucha2}, it can be observed that as $\lambda\to 0$ (i.e., the memory is sufficiently small), the convergence rate $\rho(\lambda)$ tends to $\rho(0) = \frac{\alpha(1-\beta)}{\beta(1-\alpha)}$, the classical heat equation rate in \cite[Theorem 2.8]{Martin98}.
\end{remark}

\section{Fully discrete case}\label{s:full}
To solve the semi-discrete equation \eqref{e:semid}, we use the backward Euler method in time and the implicit right-hand rectangle rule for the memory integral. Let $M \geq 2$ be an integer and $\tau := \frac{T}{M}$ be the mesh stepsize. Let $t_m := m \tau\ (m = 0, 1, \dots, M)$ be the grid points. We denote $u_{i,m}\approx u(x_i, t_m)$, with boundary values $u_{0,m} = g_1(t_m)$, $u_{N+1,m} = g_2(t_m)$, and initial data $u_{i,0} = u_0(x_i)$. Then we obtain the fully discrete scheme
\begin{equation}\label{eq:fullyd}
	\frac{u_{i,m+1}-u_{i,m}}{\tau} = \mu \frac{u_{i-1,m+1}-2u_{i,m+1}+u_{i+1,m+1}}{h^2} + \tau \sum_{l=0}^{m} K_{m+1,l+1}\,u_{i,l+1} + f_{i,m+1},
\end{equation}
for $i = 1, \dots, N$; $m = 0, \dots, M-1$, where $K_{m+1,l+1} = K(t_{m+1},t_{l+1})$ and $f_{i,m+1} = f(x_i,t_{m+1})$.

Let $\bm{u}_m=(u_{1,m},\dots,u_{N,m})^T$. Then the fully discrete scheme \eqref{eq:fullyd} can be written as
\begin{equation}\label{eq:fullydm}
	\bigl(\bm{I}_{N} - \mu\tau \bm{A}_{N} - \tau^2 K_{m+1,m+1} \bm{I}_{N}\bigr)\bm{u}_{m+1} = \bm{u}_m + \tau^2 \sum_{l=0}^{m-1} K_{m+1,l+1} \bm{u}_{l+1} + \tau \bm{f}_{m+1},
\end{equation}
where $\bm{I}_{N}$ is the $N \times N$ identity matrix and $\bm{f}_{m+1} := \bm{f}(t_{m+1})$.

\begin{theorem}(Fully discrete weak maximum principle) \label{t:fullmax}
	Let the time step satisfy
	\begin{equation}\label{FD-1}
		\tau^2 \bar K < 1.
	\end{equation}
	Assume that $\bm{u}_m$ solves the fully discrete equation \eqref{eq:fullydm} with $\bm{f}_m = (f_1, 0, \dots, 0, f_2)^T$. If $f_1, f_2 \geq 0$ and $\bm{u}_0 \geq 0$, then
	\[
	u_{i,m} \ge 0 \qquad \hbox{for} \quad i=0,\dots,N+1; \quad m = 0, \dots, M.
	\]
\end{theorem}
\begin{proof}
	For any $0 \leq m\leq M-1$, the coefficient matrix $\bm{B} := \bm{I}_N - \mu\tau \bm{A}_{N} - \tau^2 K_{m+1,m+1} \bm{I}_N$ is strictly diagonally dominant and has non-positive off-diagonal entries; it is an M-matrix. Indeed, the diagonal entries are
	\[
	1 + \frac{2\mu\tau}{h^2} - \tau^2 K_{m+1,m+1} \ge 1 - \tau^2 \bar K > 0,
	\]
	and the row sums are $1-\tau^2 K_{m+1,m+1}>0$ by using \eqref{FD-1}. Hence $\bm{B}^{-1}\ge 0$ componentwise. By induction on $m$, assuming $\bm{u}_l\ge 0$ for $l\le m$, the right-hand side is non-negative. Therefore $\bm{u}_{m+1}\ge 0$. This completes the proof.
\end{proof}

Define $\hat{\lambda} := \frac{2}{h} \arcsin\!\left(\frac{h}{2}\lambda\right)$, and the discrete barrier function
\[
\hat{\psi}_i := \frac{\sin(\hat{\lambda}(L-x_i))}{\sin(\hat{\lambda} L)}\, \|g_1(\cdot)\|_\infty + \frac{\sin(\hat{\lambda} x_i)}{\sin(\hat{\lambda} L)}\, \|g_2(\cdot)\|_\infty,\quad i = 0, 1, \dots, N+1,
\]
with $\hat{\psi}_0 = \|g_1\|_\infty$ and $\hat{\psi}_{N+1} = \|g_2\|_\infty$.

Instead of the memory condition \eqref{e:conditionc2}, in the following, we assume that the kernel satisfies the following stronger memory condition:
\begin{equation}\label{e:conditionc3}
	\bar K < \frac{4\mu}{Th^2} \sin^2\left(\frac{\pi h}{4L}\right),
\end{equation}
which implies that $\bar K < \frac{4\mu}{Th^2} \left(\frac{\pi h}{4L}\right)^2 = \frac{\mu \pi^2}{4T L^2}$ (the condition \eqref{e:conditionc2}) by using the elementary inequality $|\sin x| \leq x$. Thus, \eqref{e:conditionc3} is stronger than \eqref{e:conditionc2}. However, for $h \to 0$, the bound in \eqref{e:conditionc3} tends to $\frac{\mu \pi^2}{4T L^2}$, which is exactly the bound in \eqref{e:conditionc2}. In addition, by the definition of $\hat{\lambda}$, \eqref{e:conditionc3} implies that $0 < \hat{\lambda} < \frac{\pi}{2L}$ and $\hat{\psi}_i \geq 0$ for $i = 0, 1, \dots, N+1$.

\begin{theorem} \label{t:fullbound}
	Assume that the memory condition \eqref{e:conditionc3} and the time-step condition \eqref{FD-1} hold. Let $u_{i,m}$ be the solution of the fully discrete scheme \eqref{eq:fullyd} with zero initial data $u_{i,0}=0$ and $f_{i,m} = 0$. Then the solution satisfies the uniform bound
	\[
	|u_{i,m}| \le \hat{\psi}_i \qquad \hbox{for}\quad i = 0, 1, \dots, N+1; \quad m = 0, 1, \dots, M.
	\]
\end{theorem}
\begin{proof}
	Let \(\hat{\bm{\psi}} := (\hat{\psi}_1, \dots, \hat{\psi}_N)^T \in\mathbb{R}^N\). By the definition of $\hat{\lambda}$, we have
	\begin{equation}\label{e:9.1}
		\mu\,\frac{2\bigl(1-\cos(\hat{\lambda} h)\bigr)}{h^2} = \bar K T,
	\end{equation}
	which follows from the identity $1-\cos\theta = 2\sin^2(\theta/2)$. Then for $i = 1, \dots, N$ and $m = 0, \dots, M-1$, similar to the proof of Theorem \ref{t:dmax}, we have
	\[
	-\mu(\bm{A}_{N}\hat{\bm{\psi}})_i - \tau\sum_{l=0}^{m} K_{m+1,l+1}\hat{\psi}_i = \mu\hat{\kappa} \hat{\psi}_i - S_m \hat{\psi}_i,
	\]
	where $\hat{\kappa} = \frac{2(1-\cos(\hat{\lambda} h))}{h^2}$ and $S_m = \tau\sum_{l=0}^{m} K_{m+1,l+1}$. By \eqref{e:9.1}, $\mu\hat{\kappa} = \bar K T$, and since $K\le \bar K$, we have $0\le S_m \le T\bar K$. Hence
	\[
	\mu\hat{\kappa} - S_m \ge \bar K T - T\bar K = 0,
	\]
	so
	\begin{equation} \label{e:9.2}
		-\mu(\bm{A}_{N}\hat{\bm{\psi}})_i - \tau\sum_{l=0}^{m} K_{m+1,l+1}\hat{\psi}_i \ge 0.
	\end{equation}
	
	Let $w_{i,m} := \hat{\psi}_i - u_{i,m}$. Then $w_{i,0} = \hat{\psi}_i \ge 0$ (since $u_{i,0} = 0$). On the boundaries,
	\[
	w_{0,m} = \hat{\psi}_0 - u_{0,m} = \|g_1(\cdot)\|_\infty - g_1(t_m) \ge 0, \quad w_{N+1,m} = \|g_2(\cdot)\|_\infty - g_2(t_m) \ge 0.
	\]
	For interior points, substituting $w$ into the discrete scheme \eqref{eq:fullyd} and using \eqref{e:9.2} yields
	\begin{align*}
		&\frac{w_{i,m+1}-w_{i,m}}{\tau} - \mu\frac{w_{i-1,m+1}-2w_{i,m+1}+w_{i+1,m+1}}{h^2} - \tau\sum_{l=0}^{m} K_{m+1,l+1} w_{i,l+1}\\
		&= -\mu(\bm{A}_{N}\hat{\bm{\psi}})_i - \tau\sum_{l=0}^{m} K_{m+1,l+1}\hat{\psi}_i-f_{i,m+1} \ge 0.
	\end{align*}
	By Theorem \ref{t:fullmax}, we conclude $w_{i,m}\ge 0$ for all $i, m$, i.e. $u_{i,m} \le \hat{\psi}_i$. Similarly, we can prove $u_{i,m} \ge -\hat{\psi}_i$. Thus, $|u_{i,m}|\le \hat{\psi}_i$ for all $i,m$.
\end{proof}

As in the continuous and semi-discrete cases, the solution $\bm{u}_m$ of \eqref{eq:fullyd} can be obtained from the solutions $\bm{v}_m$ on $\Omega_1$ and $\bm{w}_m$ on $\Omega_2$, which satisfy the equations
\begin{equation}\label{e:vkBE}
	\left\{\begin{array}{ll}
		\dfrac{\bm{v}^{k+1}_{m+1} - \bm{v}^{k+1}_{m}}{\tau}
		= \mu \bm{A}_{b-1}\bm{v}^{k+1}_{m+1} + \tau \sum\limits_{l = 0}^m K_{m+1,l+1} \bm{v}^{k+1}_{l+1} \\
		\hspace*{3cm} +  \bm{f}^1(\bm{f}(t_{m+1}), g_1(t_{m+1}), \bm{w}^{k}(b - a, t_{m+1})),   \\
		\bm{v}^{k+1}(j, 0)  = \bm{u}_0(j), \quad 1 \leq j < b,
	\end{array}\right.
\end{equation}
and
\begin{equation}\label{e:wkBE}
	\left\{\begin{array}{ll}
		\dfrac{\bm{w}^{k+1}_{m+1} - \bm{w}^{k+1}_{m}}{\tau}
		= \mu \bm{A}_{N-a}\bm{w}^{k+1}_{m+1} + \tau \sum\limits_{l = 0}^m K_{m+1,l+1} \bm{w}^{k+1}_{l+1} \\ 
		\hspace*{3cm}+ \bm{f}^2 (\bm{f}(t_{m+1}), \bm{v}^{k}(a, t_{m+1}), g_2(t_{m+1})),  \\
		\bm{w}^{k+1}(j-a, 0) = \bm{u}_0(j),  \quad a < j \leq N,
	\end{array}\right.
\end{equation}
respectively. Then we have
\[
\left\{\begin{array}{ll}
	&\bigg[\bm{I}_{b - 1} - \tau \mu \bm{A}_{b-1} - \tau^2 K_{m+1,m+1} \bm{I}_{b-1} \bigg] \bm{v}^{k+1}_{m+1}\\
	&= \bm{v}^{k+1}_{m} + \tau^2 \sum\limits_{l = 0}^{m - 1} K_{m+1,l+1} \bm{v}^{k+1}_{l+1} + \tau \bm{f}^1(\bm{f}(t_{m+1}), g_1(t_{m+1}), \bm{w}^{k}(b - a, t_{m+1})),   \\
	&\bm{v}^{k+1}_0 = \bm{u}_{0,1},
\end{array}\right.
\]
and
\[
\left\{\begin{array}{ll}
	&\bigg[ \bm{I}_{N - a} - \tau \mu \bm{A}_{N-a} - \tau^2 K_{m+1,m+1} \bm{I}_{N-a} \bigg] \bm{w}^{k+1}_{m+1}\\
	&= \bm{w}^{k+1}_{m} + \tau^2 \sum\limits_{l = 0}^{m - 1} K_{m+1,l+1} \bm{w}^{k+1}_{l+1} + \tau \bm{f}^2(\bm{f}(t_{m+1}), \bm{v}^{k}(a, t_{m+1}), g_2(t_{m+1})),  \\
	& \bm{w}^{k+1}_0 = \bm{u}_{0,2},
\end{array}\right.
\]
where $\bm{u}_{0,1} := (\bm{u}_{0}(1), \dots, \bm{u}_{0}(b-1))^T$ and $\bm{u}_{0,2} := (\bm{u}_{0}(b), \dots, \bm{u}_{0}(N))^T$.

Let $\bm{d}^k_m := \bm{v}^k_m - \bm{v}_m = (d^k_{1,m}, \dots, d^k_{b-1,m})^T$ and
$\bm{e}^k_m := \bm{w}^k_m - \bm{w}_m $ = $ (e^k_{1,m}, \dots, $ $e^k_{N-a,m})^T$. Then we obtain the error equations
\begin{equation}\label{e:vkwuchaf}
	\left\{\begin{array}{ll}
		&\bigg[\bm{I}_{b - 1} - \tau \mu \bm{A}_{b-1} - \tau^2 K_{m+1,m+1} \bm{I}_{b-1} \bigg] \bm{d}^{k+1}_{m+1}\\
		&= \bm{d}^{k+1}_{m} + \tau^2 \sum\limits_{l = 0}^{m - 1} K_{m+1,l+1} \bm{d}^{k+1}_{l+1} + \tau \bm{f}^1(\bm{0}, 0, \bm{e}^{k}(b - a, t_{m+1})),   \\
		&\bm{d}^{k+1}_0 = \bm{0},
	\end{array}\right.
\end{equation}
and
\begin{equation}\label{e:wkwuchaf}
	\left\{\begin{array}{ll}
		&\bigg[ \bm{I}_{N - a} - \tau \mu \bm{A}_{N-a} - \tau^2 K_{m+1,m+1}\bm{I}_{N-a} \bigg] \bm{e}^{k+1}_{m+1}\\
		&= \bm{e}^{k+1}_{m} + \tau^2 \sum\limits_{l = 0}^{m - 1} K_{m+1,l+1} \bm{e}^{k+1}_{l+1} + \tau \bm{f}^2(\bm{0}, \bm{d}^{k}(a, t_{m+1}), 0),  \\
		& \bm{e}^{k+1}_0 = 0.
	\end{array}\right.
\end{equation}

Set
\[
\rho(\hat\lambda) := \frac{\sin(\hat\lambda \alpha L)}{\sin(\hat\lambda \beta L)} \cdot \frac{\sin(\hat\lambda (1-\beta)L)}{\sin(\hat\lambda (1-\alpha)L)}.
\]
Then $0 <\rho(\hat{\lambda}) < 1$ due to $0 < \hat{\lambda} < \frac{\pi}{2L}$.

For $i=1, \dots, N$, set $d_{i, \infty}^{k} := \max_{1\leq m \leq b-1}|d_{i,m}^{k}|$ and $e_{i, \infty}^{k} := \max_{1\leq m \leq N-a}|e_{i,m}^{k}|$.

\begin{lemma}(Interface error contraction)\label{thm:fd-two}
	Assume that the memory condition \eqref{e:conditionc3} and the time-step condition \eqref{FD-1} hold. Then the Schwarz iteration \eqref{e:vkBE}--\eqref{e:wkBE} for the fully discrete system converges, and the errors at the interface points satisfy the two-step estimates
	\[
	d_{a, \infty}^{k+2} \le \rho(\hat\lambda) d_{a, \infty}^{k},\qquad
	e_{b, \infty}^{k+2}  \le \rho(\hat\lambda) e_{b, \infty}^{k}.
	\]
\end{lemma}
\begin{proof}
	By Theorem \ref{t:fullbound}, we have
	\[
	d^{k+1}_{a,\infty} \le \frac{\sin(\hat\lambda \alpha L)}{\sin(\hat\lambda \beta L)} \,e^k_{b,\infty}, \quad
	e^{k+1}_{b,\infty}\le \frac{\sin(\hat\lambda (1-\beta)L)}{\sin(\hat\lambda (1-\alpha)L)} \,d^k_{a,\infty}.
	\]
	Further, we have the two-step contraction:
	\[
	d^{k+2}_{a,\infty} \le \frac{\sin(\hat\lambda \alpha L)}{\sin(\hat\lambda \beta L)} \, e^{k+1}_{b,\infty}
	\le \frac{\sin(\hat\lambda \alpha L)}{\sin(\hat\lambda \beta L)}\cdot\frac{\sin(\hat\lambda (1-\beta)L)}{\sin(\hat\lambda (1-\alpha)L)}\, d^{k}_{a,\infty}
	= \rho(\hat{\lambda}) d^{k}_{a,\infty},
	\]
	and the analogous estimate for the second inequality.
\end{proof}

\begin{theorem}(Fully discrete global convergence)
	\label{thm:fullydiscreteglobal}
	Assume that the memory condition \eqref{e:conditionc3} and the time-step condition \eqref{FD-1} hold. Then the Schwarz iteration \eqref{e:vkBE}--\eqref{e:wkBE} satisfies the following uniform contraction estimates:
	\begin{align*}
		d^{2k+1}_{\infty,\infty} := & \max_{1\le i\le b-1} d^{2k+1}_{i,\infty}=\max_{0\le m\le M; 1\le i\le b-1} |d^{2k+1}_{i,m}| \le \rho^k(\hat{\lambda})\, e^{0}_{b,\infty},\\
		e^{2k+1}_{\infty,\infty} := & \max_{1\le i\le N-a} e^{2k+1}_{i,\infty}=\max_{0\le m\le M; 1\le i\le N-a} |e^{2k+1}_{i,m}| \le \rho^k(\hat{\lambda})\, d^{0}_{a,\infty}.
	\end{align*}
\end{theorem}
\begin{proof}
	Apply the fully discrete barrier estimate of Theorem~\ref{t:fullbound} to \eqref{e:vkwuchaf}. Then
	\[
	|d^{2k+1}_{i,m}| \le \frac{\sin(\hat{\lambda} x_i)}{\sin(\hat{\lambda}\beta L)}\, e^{2k}_{b,\infty}\le e^{2k}_{b,\infty},
	\]
	since the sine function is strictly increasing for $0<\hat{\lambda} \alpha < \hat{\lambda}\beta L < \pi/2$. Further, by Lemma \ref{thm:fd-two}, we can obtain the first estimate, and the second one can be proved similarly.
\end{proof}

\begin{remark}\label{r:semifull}
	Since \(\arcsin z \ge z\) for \(z\ge 0\), the discrete parameter \(\hat{\lambda} = \frac{2}{h}\arcsin(\frac{h}{2}\lambda)\) satisfies \(\hat{\lambda}>\lambda\) for \(h>0\). Moreover, using the Taylor expansion \(\arcsin z = z + z^3/6 + O(z^5)\), we obtain
	\[
	\hat{\lambda} = \lambda + \frac{\lambda^3 h^2}{24} + O(h^4) \qquad (h\to 0).
	\]
	Thus \(\hat{\lambda}\) is a second-order approximation of \(\lambda\).
	
	It can be checked that the function \(a\mapsto \sin(ax)/\sin(aL)\) is strictly increasing on \(0<a<\pi/(2L)\) for \(0<x<L\), we have \(\hat{\psi}_i>\psi_i\) for all interior points and $\rho(\hat\lambda) > \rho(\lambda)$, reflecting the additional dissipation from the time discretisation. As \(h\to0\), \(\hat{\lambda}\to\lambda\) and hence \(\hat{\psi}_i\to\psi_i\) and $\rho(\hat\lambda) \to \rho(\lambda)$, so the fully discrete estimate consistently recovers the semi-discrete case in the limit. Moreover, by Theorem \ref{thm:fullydiscreteglobal}, it can be observed that as $\hat\lambda\to 0$ (i.e., the memory is sufficiently small), the convergence rate $\rho(\hat\lambda)\to\rho(0) = \frac{\alpha(1-\beta)}{\beta(1-\alpha)}$.
\end{remark}

\begin{remark}
	In fact, the condition \eqref{e:conditionc3} involves both memory and spatial stepsize. However, we can replace it with a condition that involves only memory or only spatial stepsize.
	\begin{enumerate}
		\item[(i)] If $\bar K$ satisfies the continuous memory condition \eqref{e:conditionc2}, i.e. $\bar K < \pi^2\mu/(4L^2T)$, then \eqref{e:conditionc3} is guaranteed by imposing the following condition only on the spatial stepsize $h$:
		\[
		h \le  \sqrt{ \frac{192 L^3}{\pi^3}} \sqrt{ \frac{\pi}{2L} - \sqrt{\frac{\bar K T}{\mu}}},
		\]
		using $\sin x \ge x - x^3/6$ for $x\ge0$. Note that the right-hand side is strictly positive under \eqref{e:conditionc2}.
		\item[(ii)] If the spatial stepsize $h$ satisfies the natural requirement $h\le L/2$ (at least one interior point), then \eqref{e:conditionc3} holds if we only require the following memory condition:
		\[
		\bar K < \frac{4\mu}{T (L/2)^2}\sin^2\!\left(\frac{\pi}{8}\right) = \frac{16\mu}{T L^2}\sin^2\!\left(\frac{\pi}{8}\right),
		\]
		since the function $h\mapsto \frac{4\mu}{T h^2}\sin^2(\pi h/(4L))$ is decreasing on $(0,L/2]$, its minimum is attained at $h=L/2$.
		This bound is slightly smaller than the continuous condition \eqref{e:conditionc2}, but it ensures convergence without any additional spatial stepsize restriction.
	\end{enumerate}
\end{remark}

\section{Numerical experiments}\label{s:5}
We consider the PVIDE
\begin{equation}\label{e:NE}
	\left\{\begin{array}{ll}
		\dfrac{\partial u}{\partial t}(x, t) = \mu \dfrac{\partial^2 u}{\partial x^2}(x, t) + \displaystyle\int_0^t K(t, s) u(x, s) \, ds + f(x, t), & 0 < x < 1, 0 < t \leq T,  \\
		u(0, t) = e^{-2t}, & 0 < t \leq T, \\
		u(L, t) = e^{-t}, & 0 < t \leq T, \\
		u(x, 0) = 1, & 0 \leq x \leq 1.
	\end{array}\right.
\end{equation}
We split the domain $\Omega = [0, 1] \times [0, T]$ into the two subdomains $\Omega_1 = [0,\beta] \times[0, T]$ and $\Omega_2 = [\alpha, 1] \times[0, T]$ for three pairs of values $(\alpha, \beta) \in \{(0.4, 0.6), (0.45, 0.55)$, $(0.48, 0.52)\}$. In the following examples, we choose $h = 0.01$ and $\tau=0.01$. In the figures, we plot the error of the algorithm on the grid point $b$ both for $\mu=1$ and $\mu=10$ with $T=3$. The solid line is the predicted convergence rate and the dash line is the measured one. The measured error displayed is the difference between the numerical solution on the whole domain and the solution obtained from the domain decomposition algorithm. As the initial guess of the iterated we used the initial condition constant in time.

\begin{example}\label{example0}
	In \eqref{e:NE}, we take the constant kernel $K(t, s) \equiv 0$ and $f(x, t) = - 2 (1 - x) e^{-2t} - x e^{-t}$ such that the exact solution $u(x, t) = (1-x/L)e^{-2t}+(x/L)e^{-t}$. Note that for this case \eqref{e:NE} is the heat equation considered in \cite{Martin98}.
\end{example}

\begin{figure}[htp]
	\centering
	\subfigure[$\mu=1$]{\includegraphics[width=6cm]{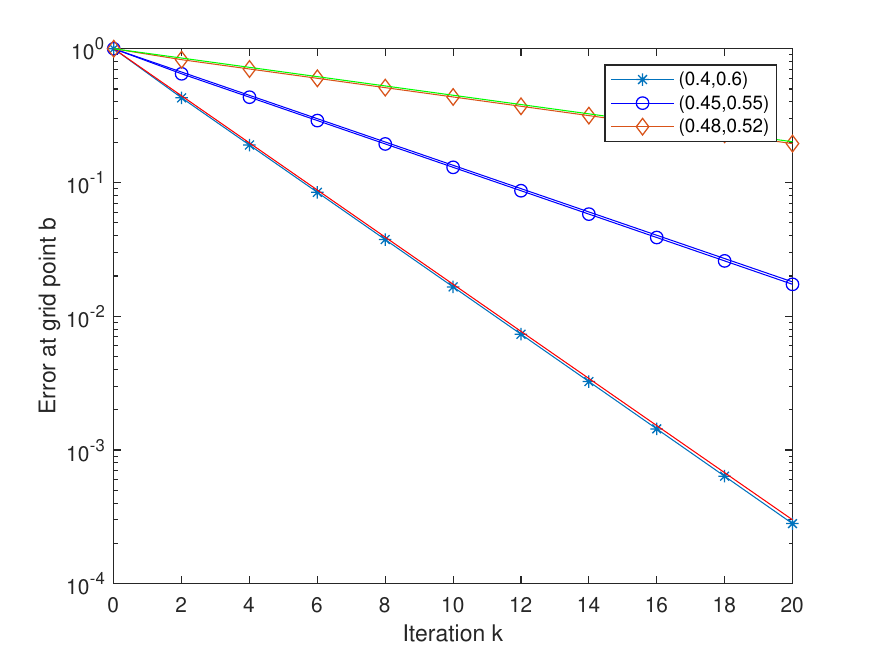}}
	\subfigure[$\mu=10$]{ \includegraphics[width=6cm]{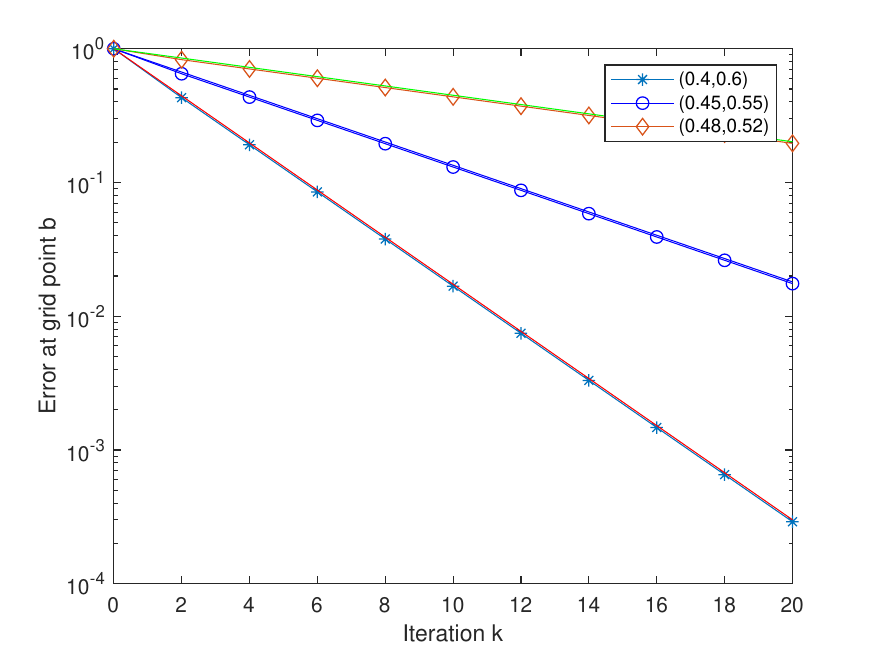}}
	\caption{The decay rate of the error for Example \ref{example0} with $K(t, s)\equiv 0$.}\label{F0}
\end{figure}

In Figure \ref{F0}, it is observed that for Example \ref{example0}, the convergence rate for the parabolic equation without memory term is consistent with the theoretical one $\rho(0) = \alpha(1-\beta)/(\beta(1-\alpha))$ in Theorem \ref{thm:fullydiscreteglobal} both for $\mu=1$ and $\mu=10$ (see also Remark \ref{r:semifull}).

\begin{example}\label{example1}
	In \eqref{e:NE}, we take the constant kernel $K(t, s) \equiv 1/2$ and the same $f(x, t)$ as Example \ref{example0}.
\end{example}

\begin{figure}[htp]
	\centering
	\subfigure[$\mu=1$]{\includegraphics[width=6cm]{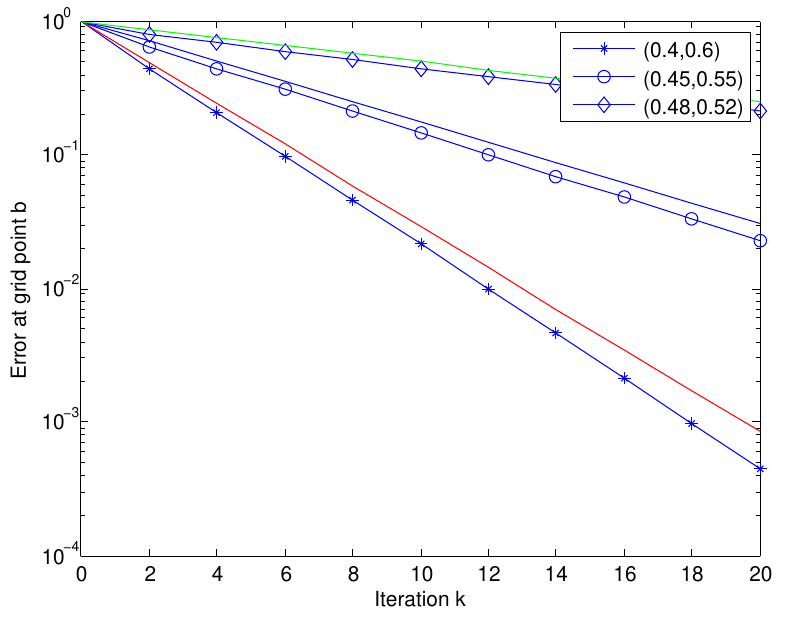}}
	\subfigure[$\mu=10$]{ \includegraphics[width=6cm]{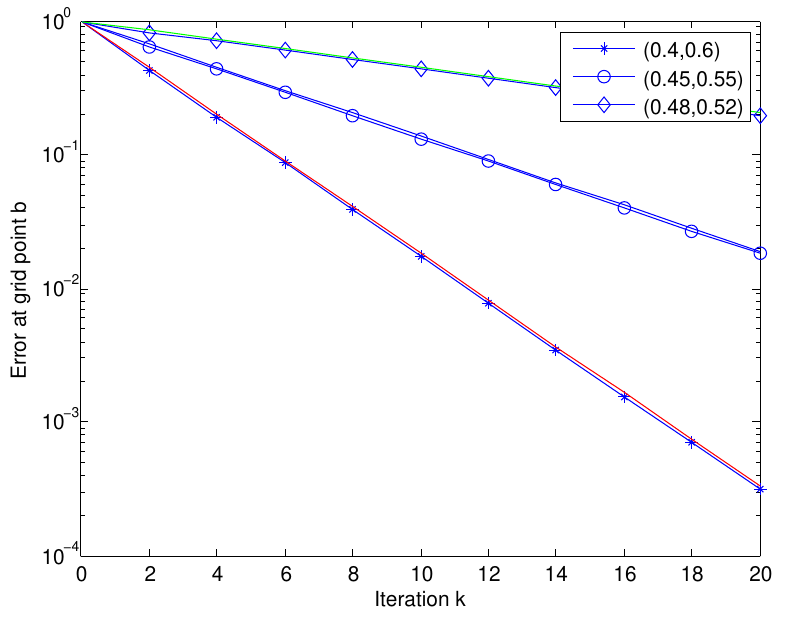}}
	\caption{The decay rate of the error for Example \ref{example1} with $K(t, s) \equiv 1/2$.}\label{F1}
\end{figure}

Now $L=1, T=3, \bar{K} = 1/2$, so the condition \eqref{e:conditionc3} satisfied both for $\mu=1$ and $\mu=10$. In Figure \ref{F1}, it is observed that for Example \ref{example1}, the convergence rate for the PVIDE with memory term (constant kernel) is consistent with the theoretical one $\rho(\hat{\lambda})=\frac{\sin(\hat\lambda \alpha L)}{\sin(\hat\lambda \beta L)} \cdot \frac{\sin(\hat\lambda (1-\beta)L)}{\sin(\hat\lambda (1-\alpha)L)}$ in Theorem \ref{thm:fullydiscreteglobal} both for $\mu=1$ and $\mu=10$ (see also Remark \ref{r:semifull}).

\begin{example}\label{example2}
	In \eqref{e:NE}, we take the non-constant kernel $K(t, s) = e^{s - t}/2$ and the same $f(x, t)$ as Example \ref{example0}.
\end{example}

\begin{figure}[htp]
	\centering
	\subfigure[$\mu=1$]{\includegraphics[width=6cm]{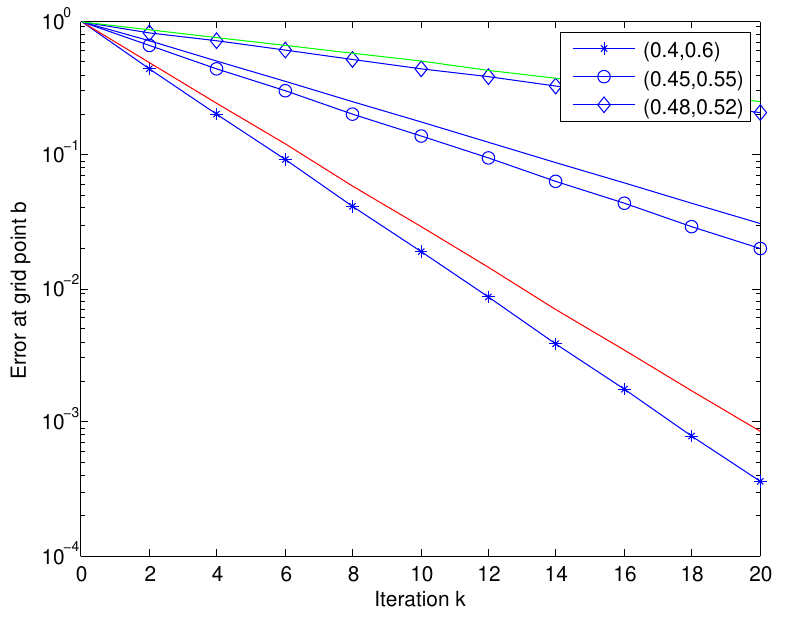}}
	\subfigure[$\mu=10$]{ \includegraphics[width=6cm]{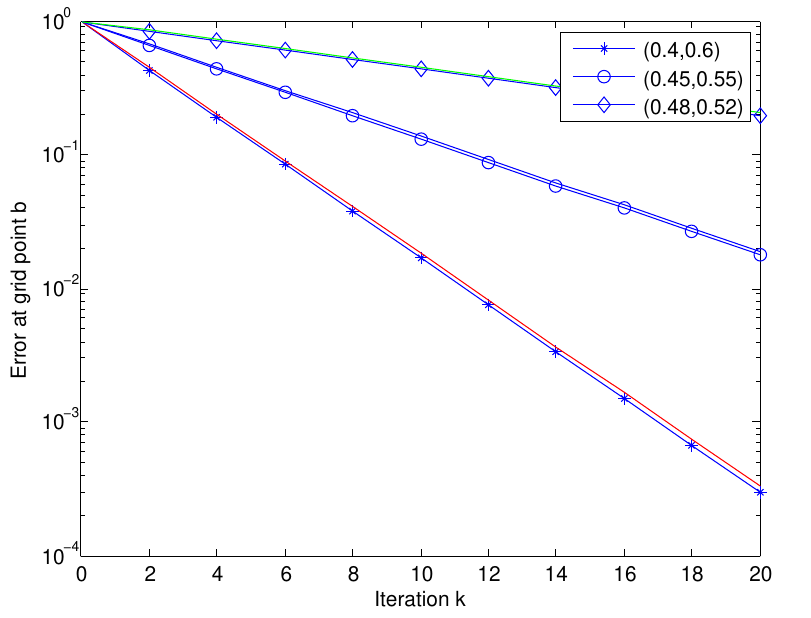}}
	\caption{The decay rate of the error for Example \ref{example2} with $K(t, s) = e^{s - t}/2$.}\label{F2}
\end{figure}

Now again we have $L=1, T=3, \bar{K} = 1/2$, so the condition \eqref{e:conditionc3} again satisfied both for $\mu=1$ and $\mu=10$. In Figure \ref{F2}, it is observed that for Example \ref{example2}, the convergence rate for the PVIDE with memory term (non-constant kernel) is consistent with the theoretical one $\rho(\hat{\lambda})=\frac{\sin(\hat\lambda \alpha L)}{\sin(\hat\lambda \beta L)} \cdot \frac{\sin(\hat\lambda (1-\beta)L)}{\sin(\hat\lambda (1-\alpha)L)}$ in Theorem \ref{thm:fullydiscreteglobal} both for $\mu=1$ and $\mu=10$ (see also Remark \ref{r:semifull}).

\begin{example}\label{example3}
	In \eqref{e:NE}, we take the non-constant kernel $K(t, s) = \sin (t s)/2$ and the same $f(x, t)$ as Example \ref{example0}.
\end{example}

\begin{figure}[htp]
	\centering
	\subfigure[$\mu=1$]{\includegraphics[width=6cm]{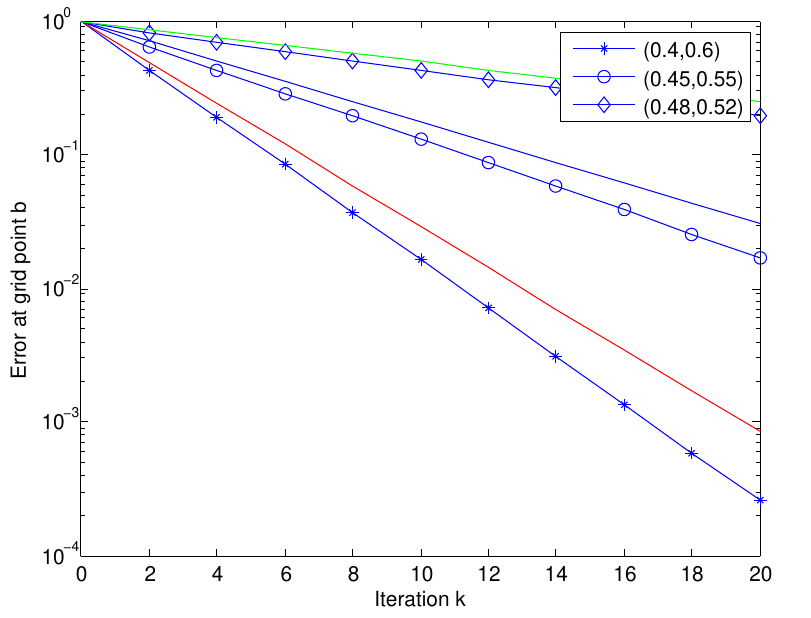}}
	\subfigure[$\mu=10$]{ \includegraphics[width=6cm]{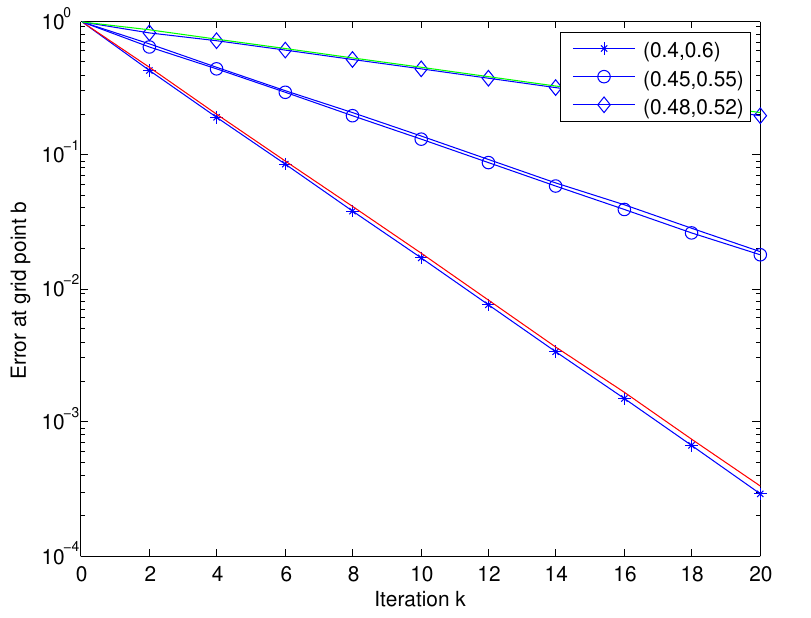}}
	\caption{The decay rate of the error for Example \ref{example3} with $K(t, s) = \sin (t s)/2$.}\label{F3}
\end{figure}

In Figure \ref{F3}, it is observed that for Example \ref{example3}, though the kernel does not satisfy $K(t,s)\geq 0$, the convergence rate is also close to $\rho(\hat{\lambda})=\frac{\sin(\hat\lambda \alpha L)}{\sin(\hat\lambda \beta L)} \cdot \frac{\sin(\hat\lambda (1-\beta)L)}{\sin(\hat\lambda (1-\alpha)L)}$ both for $\mu=1$ and $\mu=10$, which will be further studied in the future.

\section{Concluding remarks} \label{s:6}
In this paper we provide a rigorous convergence analysis of overlapping Schwarz waveform relaxation for linear PVIDEs with nonnegative memory kernels. The key challenge is the failure of the classical maximum principle due to the memory kernel. To overcome this, we established a weak maximum principle at both the continuous, semi-discrete and fully discrete levels, which enabled us to construct barrier functions and derive explicit contraction factors for the interface errors. The convergence rates are shown to reduce to the classical heat-equation results in the absence of memory, thereby recovering the well-known theory of Gander and Stuart \cite{Martin98}.

Future work will aim at extending the analysis to multiple subdomains, higher spatial dimensions, and more general time discretisations. The treatment of non-positive and weakly singular kernels and nonlinear PVIDEs also remains an important open challenge.

\bibliographystyle{amsplain}
\bibliography{references}

@book{Brunner04,
	author    = {Brunner, Hermann},
	title     = {Collocation Methods for {Volterra} Integral and Related Functional Differential Equations},
	series    = {Cambridge Monogr. Appl. Comput. Math.},
	volume    = {15},
	publisher = {Cambridge University Press},
	address   = {Cambridge},
	year      = {2004},
	URL       = {https://doi.org/10.1017/CBO9780511543234}
}

@Article{BrunnerMustapha11,
	title =	 {An $hp$-version discontinuous Galerkin method for integro-differential equations of parabolic type},
	author =	 {Brunner, H. and Mustapha, K. and Mustapha, H. and Schoetzau, D.},
	doi =		 {10.1137/100797114},
	journal =	 {SIAM Journal on Numerical Analysis},
	number =	 4,
	volume =	 49,
	year =	 2011,
	pages =	 {1369--1396},
}

@Article{Haynes23,
	title =	 {Fully discrete Schwarz waveform relaxation analysis for
	the heat equation on a finite spatial domain},
	author =	 {Haynes, R.D. and Mohammad, K.},
	doi =		 {10.1051/m2an/2023038},
	journal =	 {SIAM Journal on Numerical Analysis},
	number =	 4,
	volume =	 57,
	year =	 2023,
	pages =	 {2397--2426},
}

@book{Logan2015,
	author    = {Logan, J. David},
	title     = {Applied Partial Differential Equations},
	publisher = {Springer},
	year      = {2015},
	URL       = {https://doi.org/10.1007/978-3-319-12493-3}
}

@Article{Martin19,
	title =	 {A superlinear convergence estimate for the
	parareal Schwarz waveform relaxation algorithm},
	author =	 {Gander, M.J. and Jiang, Y.L. and Song, B.},
	doi =		 {10.1137/18M1177226},
	journal =	 {SIAM Journal on Scientific Computing},
	number =	 2,
	volume =	 41,
	year =	 2019,
	pages =	 {A1148--A1169},
}

@Article{Martin25,
	title =	 {Time parallelization for hyperbolic
	and parabolic problems},
	author =	 {Gander, M.J. and Wu, S.L. and Zhou, T.},
	doi =		 {10.1017/S0962492924000072},
	journal =	 {Acta Numerica},
	volume =	 34,
	year =	 2025,
	pages =	 {385--489},
}

@Article{Martin98,
	title =	 {Space-time continuous analysis of waveform relaxation for the heat equation},
	author =	 {Gander, M.J. and Stuart, A.M.},
	doi =		 {10.1137/S1064827596305337},
	journal =	 {SIAM Journal on Scientific Computing},
	number =	 6,
	volume =	 19,
	year =	 1998,
	pages =	 {2014--2031},
}

@book{Renardy87,
	author    = {Renardy, M. and Hrusa, W. J. and Nohel, J. A.},
	title     = {Mathematical Problems in Viscoelasticity},
	series    = {Pitman Monogr. Surveys Pure Appl. Math.},
	volume    = {35},
	publisher = {Longman Science and Technical, John
	Wiley and Sons},
	address   = {New York},
	year      = {1987},
}

@Article{Wang26,
	title =	 {A convergence estimate of the parareal optimized {S}chwarz
	waveform relaxation algorithm},
	author =	 {Wang, Jing-Yi and Song, Bo and Jiang, Yao-Lin},
	doi =		 {10.1007/s10915-026-03229-4},
	journal =	 {Journal of Scientific Computing},
	number =	 1,
	volume =	 107,
	year =	 2026,
	pages =	 {Paper No. 13},
}

@Article{Zhao16,
 	title =	 {The analytical solution of parabolic {V}olterra
 	integro-differential equations in the infinite domain},
 	author =	 {Zhao, Yun and Zhao, Fengqun},
 	doi =		 {10.3390/e18100344},
 	journal =	 {Entropy},
 	number =	 10,
 	volume =	 18,
 	year =	 2016,
 	pages =	 {Paper No. 344},
 }

\end{document}